\documentclass[11pt,reqno]{amsart}
\usepackage[a4paper,textwidth=157mm,textheight=238mm,centering,headsep=16pt]{geometry}
\usepackage[T1]{fontenc}
\usepackage{lmodern}
\usepackage{amsmath,amssymb,booktabs}
\usepackage{graphicx}
\IfFileExists{fig_lattice.pdf}{}{\usepackage{tikz}}
\usepackage[expansion=false]{microtype}
\usepackage[hidelinks]{hyperref}
\hypersetup{pdftitle={Recurrence congruences for primes represented by quadratic forms},
  pdfauthor={Junmin Yan},pdfsubject={Number theory}}
\newtheorem{mainthm}{Theorem}

\newtheorem{theorem}{Theorem}[section]
\newtheorem{lemma}[theorem]{Lemma}
\newtheorem{proposition}[theorem]{Proposition}
\newtheorem{corollary}[theorem]{Corollary}

\numberwithin{equation}{section}
\newcommand{\Q}{\mathbb Q}
\newcommand{\Z}{\mathbb Z}
\newcommand{\F}{\mathbb F}
\newcommand{\OO}{\mathcal O}
\newcommand{\PP}{\mathfrak P}
\newcommand{\one}{\mathbf{1}}
\newcommand{\calS}{\mathcal S}
\newcommand{\calP}{\mathcal P}
\newcommand{\mq}{\mu_{\mathrm q}}
\DeclareMathOperator{\Gal}{Gal}

\DeclareMathOperator{\Dih}{Dih}
\DeclareMathOperator{\Spl}{Spl}
\DeclareMathOperator{\Frob}{Frob}
\DeclareMathOperator{\disc}{disc}
\DeclareMathOperator{\ord}{ord}
\DeclareMathOperator{\Span}{span}
\DeclareMathOperator{\N}{N}

\title{The Least Order of a Recurrence Congruence for Primes Represented by Quadratic Forms}
\author{Junmin Yan}
\address{School of Mathematics and Statistics, Wuhan University, Wuhan 430072, China}
\email{glorysensitives@gmail.com}

\begin{document}
\begin{abstract}
Let \(Q\) be a primitive positive definite integral binary quadratic form.
We determine the least order of an integral linear recurrence \(u\)
such that a prime \(p\) is represented by \(Q\) if and only if
\(u(p)\equiv u(1)\pmod p\). The answer is unchanged if one allows
errors of density zero. For discriminant \(-220\) the three orders are
\(4,6,6\). In the first case we prove Ratajczak's conjecture for
\(x^2+55y^2\). For complete splitting in a Galois extension the least
order can depend on the field. We give two fields with isomorphic
Galois groups for which it is \(18\) and \(27\), respectively.
\end{abstract}
\maketitle

\section{Introduction}

Put \(b(0)=2,\ b(1)=1,\ b(2)=0,\ b(3)=-1\), and
\begin{equation}\label{eq:b}
 b(k+4)=-b(k+3)-b(k+2)+b(k+1)-b(k) \qquad(k\geq 0).
\end{equation}
The first primes \(p\) for which \(b(p)\equiv1\pmod p\) are
\(59,71,199,229,251\). In 2017 Ratajczak \cite{OEIS} observed that
these are also the first primes of the form \(x^2+55y^2\).

\begin{mainthm}[Ratajczak's conjecture]\label{thm:A}
For every prime \(p\),
\[
   p=x^2+55y^2\quad(x,y\in\Z)
   \qquad\Longleftrightarrow\qquad b(p)\equiv1\pmod p .
\]
\end{mainthm}

The residue also detects representation by the other forms of
discriminant \(-220\). In fact, if \(p\nmid110\) and
\(t=b(p)\bmod p\), we have
\begin{equation}\label{eq:two}
\begin{aligned}
 p=5x^2+11y^2       &\quad\Longleftrightarrow\quad t=-2,\\
 p=7x^2+2xy+8y^2    &\quad\Longleftrightarrow\quad 55t(t+1)+34=0 .
\end{aligned}
\end{equation}
Here \(x,y\) are integers, and the equalities on the right are in \(\F_p\).
Can one test either form by \(u(p)\equiv u(1)\pmod p\) at every prime?
In both cases the least possible order is six.

By an integral recurrence of order \(d\geq1\) we mean a sequence
\(u\colon\Z_{\geq0}\to\Z\) annihilated by a monic \(g\in\Z[X]\)
of degree \(d\), where \(X\) acts by the forward shift.
The relation holds from index zero. We allow multiple roots and the root zero.
For a set of primes \(\calS\), let \(d(\calS)\) be the least such \(d\) for which
\begin{equation}\label{eq:test}
 p\in\calS\qquad\Longleftrightarrow\qquad u(p)\equiv u(1)\pmod p
\end{equation}
at every prime. For \(d^*(\calS)\) we allow an arbitrary integer \(t\)
in place of \(u(1)\). A subscript \(0\) allows an exceptional set of natural
density zero relative to the primes.
An empty minimum is \(+\infty\).

For a finite abelian group \(B=\prod_i C_{q_i}\), written in elementary
divisors (each \(q_i\) is a prime power greater than one), put
\[
  \nu(B)=\sum_i q_i+
  \begin{cases}2&\text{if }\exp B\mid 2,\\0&\text{otherwise}.\end{cases}
\]
Thus \(\nu(1)=2\). In fact \(\nu(B)\) is the least faithful permutation degree of
\(\Dih(B)=B\rtimes C_2\), with inversion action (Lemma~\ref{lem:dih}).

\begin{mainthm}\label{thm:B}
Let \(a\) be the proper class of a primitive positive definite integral
binary quadratic form, \(A\) its proper class group, and \(\calS_a\) the
set of primes it represents. Put
\[
 B=\begin{cases}
       A/\langle a^2\rangle &\text{if }\ord(a)=4,\\
       A &\text{otherwise}.
    \end{cases}
\]
Then
\[
 \begin{aligned}
 d^*(\calS_a)=d^*_0(\calS_a)&=\nu(B),\\
 d(\calS_a)=d_0(\calS_a)&=\nu(B)+2\,\one_{\{a\ne1\}} .
 \end{aligned}
\]
The formulas hold for every finite modification of \(\calS_a\).
\end{mainthm}

When \(a\ne a^{-1}\), the pair \(\{a,a^{-1}\}\) is a coset of a
subgroup precisely when \(a\) has order four. This accounts for the
quotient in Theorem~\ref{thm:B}. The last summand has a different
origin. A recurrence with squarefree polynomial satisfies
\(u(p)\equiv u(1)\pmod p\) at almost all primes splitting completely
in its splitting field. A nonprincipal class has to exclude primes
splitting completely in the compositum with the ring class field.
A multiple root is therefore necessary. Conversely, adding \(ck\) to
\(u(k)\) changes \(u(1)\) by \(c\) and leaves \(u(p)\bmod p\) unchanged.

For a finite Galois extension \(E/\Q\), let \(\Spl(E)\) denote the primes
splitting completely in \(E\). For a nontrivial finite group \(G\), write
\[
 \mu(G)=\min_{G\hookrightarrow S_r} r,\qquad
 \mq(G)=\min\{r:\text{some subgroup of }S_r\text{ maps onto }G\}.
\]
The Galois group of a recurrence acts faithfully on its distinct roots.
If its splitting field contains \(E\), restriction gives a quotient
isomorphic to \(G\). The two degrees can differ \cite[p.~312]{KP}.

\begin{mainthm}\label{thm:C}
Let \(G=\Gal(E/\Q)\ne1\). For any finite modification \(\calS\)
of \(\Spl(E)\),
\[
 \mq(G)\leq d_0(\calS)=d(\calS)=d(\Spl(E))\leq\mu(G).
\]
Every recurrence of minimum order for this problem has a squarefree
characteristic polynomial. There are two Galois extensions of \(\Q\)
with the same extraspecial group of order \(3^5\) and exponent three
for which the minima are respectively \(18\) and \(27\).
\end{mainthm}

Rosen \cite[Theorem~2.2 and Corollary~1.3]{Rosen} characterized
Frobenian sets by congruences for rational recurrences, up to finitely
many primes. Rosen, Takeyama, Tasaka and Yamamoto
\cite[Theorems~1.3 and~1.6]{RTTY} constructed class indicators from
a normal element. See also Hori and Kida \cite{HK}.
We ask for the least order, keeping track of the comparison value and of
every exceptional prime. For quadratic forms the lower bound uses the
abelian quotients theorem of Lee et al.\ \cite[Corollary~1.2]{Lee}.
In the last example of Theorem~\ref{thm:C} the obstruction comes from
decomposition groups.

The proofs of Theorems~\ref{thm:A}, \ref{thm:B} and \ref{thm:C}
occupy \S\ref{sec:quartic}, \S\S\ref{sec:local}--\ref{sec:forms} and
\S\S\ref{sec:split}--\ref{sec:fields}, respectively. In the appendix
we fix the initial vector and vary the polynomial by translation.

\section{The quartic}\label{sec:quartic}

\subsection{Two quadratic equations}
Let \(x\) be a root of \(f=X^4+X^3+X^2-X+1\). Dividing by \(x^2\)
gives
\[
       w^2-w+3=0,\qquad w=x^{-1}-x .
\]
Put \(r=1-2w\) and \(z=x+x^{-1}\). Then
\begin{equation}\label{eq:basis}
 r^2=-11,\qquad z^2=(3-r)/2,\qquad 4x=2z-1+r .
\end{equation}
In particular \(y=1+2x+2x^2=(1+r)z/2\) satisfies \(y^2=-1+2r\).
This gives the change of generator from \(f\) to the polynomial
\(Y^4+2Y^2+45\) of Williams and Liu \cite[Theorem~4.1]{WL}.
Indeed \(y\) recovers \(r\), then \(z\), then \(x\).

Write \(s=\sqrt{-11}\), and choose \(u^2=(3-s)/2,\ v^2=(3+s)/2\),
with \(uv=h=\sqrt5\). By \eqref{eq:basis} the four roots
\(\alpha_0,\alpha_1,\alpha_2,\alpha_3\) of \(f\) correspond in order to
\[
              (r,z)=(s,u),\quad(s,-u),\quad(-s,v),\quad(-s,-v).
\]
The two radicands have norm five and sum three, so they generate
distinct prime ideals in \(\Q(s)\). Their square classes are therefore
independent. Thus the splitting field \(H=\Q(s,u,v)\) has degree eight.
Its Galois group is the dihedral group of order eight, consisting of all
permutations preserving the partition
\(\{\{\alpha_0,\alpha_1\},\{\alpha_2,\alpha_3\}\}\).

\begin{figure}[!htb]
\centering
\IfFileExists{fig_lattice.pdf}{%
  \includegraphics[trim=49bp 16bp 44bp 14bp,clip,width=.73\linewidth]{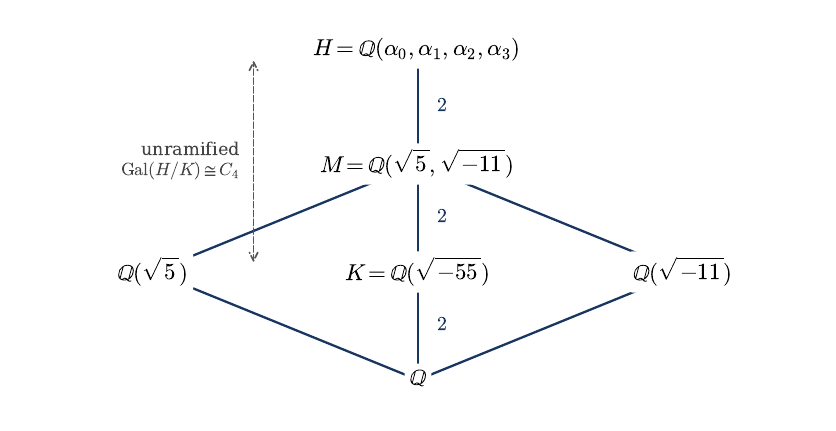}%
}{%
  \begin{tikzpicture}[x=1.055mm,y=1.079mm,inner sep=1mm,outer sep=0pt,
      field/.style={draw=blue!30!black!88!white,line width=.95pt},
      degree/.style={midway,right=1.5mm,text=blue!30!black!88!white,font=\small}]
    \node (H) at (0,54) {\(H=\Q(\alpha_0,\alpha_1,\alpha_2,\alpha_3)\)};
    \node (M) at (0,36) {\(M=\Q(\sqrt{5},\sqrt{-11})\)};
    \node (K) at (0,18) {\(K=\Q(\sqrt{-55})\)};
    \node (L) at (-42,18) {\(\Q(\sqrt{5})\)};
    \node (R) at (42,18) {\(\Q(\sqrt{-11})\)};
    \node (Q) at (0,0) {\(\Q\)};
    \draw[field] (H) -- node[degree] {\(2\)} (M)
                     -- node[degree] {\(2\)} (K)
                     -- node[degree] {\(2\)} (Q);
    \draw[field] (M) -- (L) -- (Q) -- (R) -- (M);
    \draw[<->,dashed,black!70,line width=.7pt] (-26,52) -- (-26,20);
    \node[anchor=east,align=right,font=\small,black!80] at (-27,36)
      {unramified\\\(\Gal(H/K)\cong C_4\)};
  \end{tikzpicture}%
}
\caption{The three quadratic subfields of \(H\) and their compositum \(M\).
Each solid line denotes a quadratic extension.}
\label{fig:lattice}
\end{figure}

The rotation \(\tau\colon(u,v)\mapsto(v,-u)\) changes the signs of
both \(s\) and \(h\). Hence \(\tau\) fixes \(sh\), while \(\tau^2\) fixes
\(s\) and \(h\) separately. By degrees, the fixed fields of
\(\langle\tau\rangle\) and \(\langle\tau^2\rangle\) are respectively
\(K=\Q(sh)=\Q(\sqrt{-55})\) and \(M=\Q(s,h)\) (Figure~\ref{fig:lattice}).

\begin{lemma}\label{lem:H}
The field \(H\) is both the Hilbert class field of \(K\) and the ring
class field of the order \(\Z[\sqrt{-55}]\).
\end{lemma}
\begin{proof}
The two factors \(X^2+(1\pm s)X/2-1\) of \(f\) have resultant \(11\)
and discriminants with product \(5\). Hence \(\disc(f)=5\cdot11^2\).
At \(11\) both radicands are units. At each prime of \(\Q(s)\) above
\(5\) just one has valuation one and the other is a unit.
At odd residue characteristic adjoining the square root of a unit is
unramified. Thus \(H/\Q\) has ramification index two at \(5\) and
at \(11\), as does \(K/\Q\). It follows that \(H/K\) is unramified.

The cyclic extension \(H/K\) is consequently contained in the Hilbert
class field, which in turn is contained in the ring class field in the
statement. The latter has degree four over \(K\). Indeed its reduced
primitive forms are
\begin{equation}\label{eq:forms}
      [1,0,55],\quad[5,0,11],\quad[7,2,8],\quad[7,-2,8].
\end{equation}
For this list one need only use \(|b|\leq a\leq c\),
\(3a^2\leq220\) and \(4ac=b^2+220\), with the usual boundary
convention. Both inclusions are equalities by degree
\cite[\S\S2, 7, 9]{Cox}.
\end{proof}

Let \(p\nmid110\). If \(p\) splits in \(K\), the two ideals of norm
\(p\) in the order have inverse classes. By reciprocity their Artin
symbols form the Frobenius class over \(\Q\). The forms representing
\(p\) are precisely those in the two ideal classes, which may coincide.
An inert prime is represented by none of the forms.
The first class in \eqref{eq:forms} is principal. The second is
the unique class of order two. The last two are inverse generators of
\(\Gal(H/K)\) and represent the same integers. Thus the three sets
correspond to the identity, the central involution and the two
four-cycles, respectively. Among \(2,5,11\) only \(5,11\) are
represented, both by the second form alone.

\subsection{One residue, five classes}
In \(\Q[X]/(f)\) write \(x=X\bmod f\). For a sequence with
polynomial \(f\), let \(\lambda\) be the linear form taking
\(1,x,x^2,x^3\) to its initial values. Its \(k\)-th term is
\(\lambda(x^k)\). In this algebra we have
\[
  z=1-x^2-x^3,\qquad r=1-2z+4x,\qquad rz=1+4x+5x^2+x^3.
\]
For the sequence \(b\), the initial values therefore give
\begin{equation}\label{eq:lambdab}
       \bigl(\lambda(1),\lambda(r),\lambda(z),\lambda(rz)\bigr)
                         =(2,0,3,5).
\end{equation}
It is the vanishing of \(\lambda(r)\) that leads to \(t(t+1)\).

Over \(H\) the algebra is a product of four copies of \(H\).
For \(\sigma\in\Gal(H/\Q)\), put \(x_\sigma=(\sigma\alpha)_\alpha\),
with \(\alpha\) running through the roots. Define \(r_\sigma,z_\sigma\)
in the same way, and put \(B_\sigma=\lambda_H(x_\sigma)\) by extension
of scalars. At a prime \(\PP\mid p\nmid55\) the four roots remain
distinct. If \(\sigma=\Frob_{\PP}\) is arithmetic Frobenius, then
\(x^p\equiv x_\sigma\pmod{\PP}\) in these coordinates. The inverse
Vandermonde matrix is integral at \(\PP\), so
\begin{equation}\label{eq:quarticred}
                       b(p)\equiv B_\sigma\pmod{\PP}.
\end{equation}

Let \(c\) denote the central involution, \(T\) the transpositions,
\(S\) the other two double transpositions and \(R\) the four-cycles.
Put \(z'=h/z=h(3+r)z/10\). Exchanging the two pairs replaces \(z\)
by \(z'\), up to signs. Multiplication by \(r/s\) changes the sign on
just one pair. Since \(r_\sigma=\pm r\),
\eqref{eq:basis} and \eqref{eq:lambdab} give
\[
        2B_\sigma+1=\lambda_H(z_\sigma),\qquad
        4B_\sigma(B_\sigma+1)=\lambda_H(z_\sigma)^2-1.
\]
The last expression is rational on each class. In the table the signs
in each column denote unordered pairs of values.
\begin{equation}\label{eq:quartictable}
\begin{array}{ccccc}
\toprule
 \text{class}& r_\sigma& z_\sigma&2B_\sigma+1&B_\sigma(B_\sigma+1)\\
\midrule
 1 &r& z&3&2\\
 c &r&-z&-3&2\\
 T &r&\pm rz/s&\pm 5/s&-9/11\\
 S &-r&\pm z'&\pm 7/h&11/5\\
 R &-r&\pm rz'/s&\pm 9/(sh)&-34/55\\
\bottomrule
\end{array}
\end{equation}
For example \(\lambda_H(z')=h(3\cdot3+5)/10=7/h\), while
\(\lambda_H(rz'/s)=h(3\cdot5-11\cdot3)/(10s)=-9/(sh)\).

\begin{proposition}\label{prop:five}
For \(p\nmid55\), put \(t=b(p)\bmod p\) and \(q=t(t+1)\).
Exactly one of the following conditions holds, and the corresponding
row gives the Frobenius class at \(p\).
\[
\begin{array}{clc}
\toprule
 \text{class}&\text{condition in }\F_p&\text{factor degrees of } f\bmod p\\
\midrule
 1 & t=1 &1,1,1,1\\
 c & t=-2,\quad t\ne0 &2,2\\
 T & 11q+9=0,\quad t\ne-2 &1,1,2\\
 S & 5q-11=0 &2,2\\
 R & 55q+34=0 &4\\
\bottomrule
\end{array}
\]
\end{proposition}
\begin{proof}
First omit the two inequalities. Equations \eqref{eq:quarticred}
and \eqref{eq:quartictable} give the equality in the correct row.
For the first two rows use \(B_1=1,\ B_c=-2\) before reduction.
The differences between distinct entries in the last column of
\eqref{eq:quartictable} have numerators, up to sign,
\(1,31,144,166\) in lowest terms. Also \(1=-2\) only in characteristic
three. It remains to consider \(2,3,31,83\).

At \(2\), \(f\bmod2\) is the irreducible fifth cyclotomic polynomial,
and \(t=0\) satisfies the equalities for \(c,R\). At \(3\), \(t=-1\)
satisfies only the equality for \(T\).
Since \(31=5\cdot2^2+11\), the class at \(31\) is \(c\). Here \(t=-2\)
also satisfies the equality for \(T\).
At \(83\) both \(5\) and \(-11\) are nonsquares, so Frobenius changes
the signs of \(h\) and \(s\) and belongs to \(R\). Only the entries for
\(S,T\) coincide at this prime.
The two inequalities remove exactly the two unwanted matches.
The factor degrees are the cycle lengths.
\end{proof}

\begin{proof}[Proof of Theorem~\ref{thm:A} and \eqref{eq:two}]
Apply Proposition~\ref{prop:five} to the classes in \eqref{eq:forms}.
At \(2,5,11\) the residues of \(b(p)\) are \(0,0,4\), respectively,
by \eqref{eq:b}. None of these primes is of the form \(x^2+55y^2\).
\end{proof}

\begin{corollary}\label{cor:powers}
For \(p\nmid110\) and \(j\geq1\),
\[
 b(p^j)\equiv1\pmod p
       \quad\Longleftrightarrow\quad \ord(\Frob_{\PP})\mid j.
\]
At \(2\) this congruence holds precisely for \(j\equiv0,3\pmod4\),
and at \(5,11\) it never holds.
\end{corollary}
\begin{proof}
Use \(\sigma^j\) in \eqref{eq:quarticred}. By \eqref{eq:quartictable}
a nonidentity element can give \(1\) at an odd unramified prime only
at \(3\) or \(31\). There Frobenius has order two and the odd powers
have already been checked. At \(2\) use \(x^5=1\) modulo \(2\).
For \(p=5,11\) the respective factorizations are
\[
 (X+2)^2(X^2+2X-1),\qquad (X^2-5X-1)^2 .
\]
Thus \(f\bmod p\) divides \((X^{p^2}-X)^p\), and the residues for
\(j\geq1\) alternate between \(0,4\) and \(4,6\), respectively,
by reduction at \(j=1,2\).
\end{proof}

\subsection{Composite indices}\label{sec:composite}
For composite integers both implications can fail. Indeed
\(56=1^2+55\) but \(b(56)\equiv15\pmod{56}\), whereas
\(b(586)\equiv1\pmod{586}\) and \(586\equiv2\pmod4\) is not a
difference of two squares modulo four. For the latter computation,
\[
      x^{586}\equiv218+451x+164x^2+300x^3\pmod{586}.
\]
There are even infinitely many composite \(m\) for which
\(u(m)\equiv u(1)\pmod m\) for \emph{every} integral initial vector
of \eqref{eq:b}. By \cite[Corollary~1.2]{BGY} (see also \cite{Grantham})
there are infinitely many Carmichael numbers \(m\) all of whose prime
factors split completely in \(H\). For each \(p\mid m\),
\(p-1\mid m-1\) and \(f\) splits with distinct roots modulo \(p\).
Hence \(x^m=x\) modulo \(p\), and therefore modulo \(m\) by
squarefreeness. Now apply any integral linear form.

\section{Frobenius and the order of a recurrence}\label{sec:local}

\subsection{Reduction at a prime}
Let \(g\in\Z[X]\) be monic of positive degree, with splitting field \(F\)
and group \(\Gamma\). Write
\[
 g=\prod_{\alpha\in\Omega}(X-\alpha)^{m_\alpha},\qquad
 g_0=\prod_{\alpha\in\Omega}(X-\alpha),\qquad m=\max_\alpha m_\alpha ,
\]
where \(\Omega\) is the set of distinct roots. Given an integral
recurrence \(u\) with polynomial \(g\), let \(x=X\bmod g\) in
\(\Q[X]/(g)\). As before \(u(k)=\lambda(x^k)\), with \(\lambda\)
integral on the power basis. For \(\sigma\in\Gamma\), define \(H_\sigma\in F[X]/(g)\)
and \(B(\sigma)\in F\) by
\begin{equation}\label{eq:crt}
 H_\sigma\equiv\sigma\alpha\pmod{(X-\alpha)^{m_\alpha}}
   \quad(\alpha\in\Omega),\qquad B(\sigma)=\lambda_F(H_\sigma).
\end{equation}
In particular \(B(\sigma)\) is a fixed \(F\)-linear function of the row
\(y_\sigma=(\sigma\alpha)_{\alpha\in\Omega}\), even with multiple roots.
If \(g\) is squarefree then \(H_1=x\), so \(B(1)=u(1)\).

\begin{lemma}\label{lem:local}
If \(p\nmid\disc(g_0)\), \(\PP\mid p\) in \(F\), and \(p^j\geq m\)
with \(j\geq1\), then
\[
              u(p^j)\equiv B(\Frob_{\PP}^{\,j})\pmod{\PP}.
\]
For \(P\in\Z[Y]\) the primes with \(P(u(p^j))\equiv0\pmod p\)
coincide, up to finitely many primes, with the Frobenius condition
\[
             Z_{j,P}=\{\sigma\in\Gamma:P(B(\sigma^j))=0\}.
\]
For fixed \(j\) their density is \(|Z_{j,P}|/|\Gamma|\).
\end{lemma}
\begin{proof}
Uniqueness in \eqref{eq:crt} gives
\(B(\tau\sigma\tau^{-1})=\tau B(\sigma)\).
As \(p\nmid\disc(g_0)\), the prime \(p\) is unramified in \(F\)
and the factors in \eqref{eq:crt} are pairwise comaximal over \(\OO_{F,\PP}\), so the interpolation is
integral there. In the residue field, for \(\sigma=\Frob_{\PP}\),
\[
   X^{p^j}-\overline{\sigma^j\alpha}
                   =(X-\bar\alpha)^{p^j}.
\]
Since \(p^j\geq m_\alpha\) for each \(\alpha\), we obtain
\(x^{p^j}=H_{\sigma^j}\) after reduction. Apply \(\lambda\).

For one representative \(\sigma\) of each class outside
\(Z_{j,P}\), put \(K_\sigma=F^{C_\Gamma(\sigma)}\) and
\(w_\sigma=P(B(\sigma^j))\in K_\sigma^\times\).
Apart from the primes excluded in the statement, only divisors of
the numerators of \(\N_{K_\sigma/\Q}(w_\sigma)\) in lowest terms
need be checked. Indeed \(w_\sigma\) is integral at every prime over
\(p\), so vanishing at any one makes the norm divisible by \(p\).
Chebotarev's theorem gives the density \cite[Chap.~VII]{ANT}.
\end{proof}

The lemma applies to rational initial values on omitting their
denominator primes. For squarefree \(g\), interpolation gives
\begin{equation}\label{eq:binet}
 B(\sigma)=\sum_\alpha c_\alpha\,\sigma\alpha,\qquad
 c_\alpha=\lambda_F\left(\frac{g(X)}{(X-\alpha)g'(\alpha)}\right).
\end{equation}
This is the form of the Frobenius calculation we shall use in the appendix.
For related trace and Newton sum criteria see
\cite[Theorem~5.3]{DD} and \cite{BK}.

\subsection{The necessary field}
Fix an algebraic closure of \(\Q\).
Let \(C\) be a nonempty proper union of conjugacy classes in
\(G=\Gal(E/\Q)\), and let \(\calP_E(C)\) denote the unramified primes
with Frobenius in \(C\). Put
\begin{equation}\label{eq:quot}
 N_C=\{s\in G:sC=C\},\quad L=E^{N_C},\quad Q=G/N_C,\quad
 D=\text{image of }C\text{ in }Q .
\end{equation}
The subgroup \(N_C\) is normal since \(C\) is stable under conjugation.
Thus \(C\) is the full inverse image of \(D\).

\begin{lemma}\label{lem:necessary}
Suppose \(P(u(p))\equiv0\pmod p\) agrees with \(\calP_E(C)\) up to
density zero. Then \(L\subseteq F\), and \(g\) has at least \(\mq(Q)\)
distinct nonrational roots. If \(P(Y)=Y-u(1)\) and \(1\notin C\),
then \(g\) has a multiple root and \(\deg g\geq\mq(Q)+2\).
\end{lemma}
\begin{proof}
Let \(\rho_E,\rho_F\) be restriction from \(\Gal(EF/\Q)\).
Lemma~\ref{lem:local} and Chebotarev give
\begin{equation}\label{eq:pull}
                    \rho_F^{-1}(Z_{1,P})=\rho_E^{-1}(C).
\end{equation}
Otherwise a whole conjugacy class would contribute positive error
density. The left side is invariant under multiplication by
\(\ker\rho_F\), so \(\rho_E(\ker\rho_F)\subseteq N_C\).
This gives the inclusion. The action of \(\Gamma\) on the nonrational
roots is faithful, and \(\Gamma\) maps onto \(Q\).

Under the last hypotheses, \eqref{eq:pull} gives \(B(1)\ne u(1)\).
A repeated rational root contributes at least two to the degree beyond
the nonrational roots. A repeated nonrational root has at least two
conjugates, each repeated.
\end{proof}

\subsection{Changing finitely many primes}
The normalization at zero will allow us to remove exceptional primes
without increasing the order.

\begin{lemma}\label{lem:scaling}
Let \(w(k)\) be rational with a monic integral annihilator of degree
\(d\), \(w(0)=0\) and \(w(1)\in\Z\).
Suppose \(w(p)\equiv1\pmod p\) recognizes a set \(\calS\) outside
finitely many primes. There are an integral recurrence \(v\) of
order \(d\) and an integer \(A\) such that
\[
 v(0)=0,\quad v(1)=A w(1),\qquad
 p\in\calS\quad\Longleftrightarrow\quad v(p)\equiv A\pmod p .
\]
The roots are multiplied by a common positive integer, with
multiplicities preserved.
\end{lemma}
\begin{proof}
If \(m\) clears the initial denominators, it clears every term.
Replace \(w(k)\) by \(u(k)=m^{k-1}w(k)\). This is integral also for
\(k=0,1\), and Fermat's theorem preserves the test away from \(m\).
Now let \(M\) be the product of the primes wrongly accepted by \(u\),
and \(A\) the product of the primes wrongly rejected. Empty products
are one. Put
\[
                        v(k)=A M^{k-1}u(k).
\]
At \(p\mid A\) both \(v(p)\) and \(A\) vanish modulo \(p\).
At \(p\mid M\) only \(v(p)\) vanishes. Elsewhere Fermat's theorem
applies again. A scaling by \(M\) changes the polynomial \(g\) into
\(M^d g(X/M)\), since the same formula for the sequence holds also at zero.
\end{proof}

\subsection{Separating a set of permutations}\label{sec:separate}
We record the linear algebra needed for both minima. Let \(F/\Q\)
be Galois with group \(\Gamma\), and let \(\Omega=\coprod_i\Gamma/H_i\)
be a faithful finite \(\Gamma\)-set. The embeddings of the factors give
\begin{equation}\label{eq:descent}
 V=\prod_i F^{H_i},\qquad V\otimes_\Q F\simeq F^\Omega.
\end{equation}
The image of \(V\) is Zariski dense in \(F^\Omega\). Indeed a rational
basis of \(V\) becomes an \(F\)-basis on the right, and a polynomial
vanishing on \(\Q^{|\Omega|}\) is zero. In these coordinates the
semilinear action is
\[
           (\tau\star v)_\omega=\tau(v_{\tau^{-1}\omega}).
\]
If \(x\in V\), write \(y_\sigma=(x_{\sigma\omega})_\omega\).
Then \(\tau\star y_\sigma=y_{\tau\sigma\tau^{-1}}\).
When the coordinates of \(x\) are distinct, they generate \(F\) over
\(\Q\) by faithfulness, and \(x\) generates the algebra \(V\) by
interpolation.

\begin{lemma}\label{lem:sep}
Let \(D\) be a nonempty proper union of classes in \(\Gamma\).
Choose \(\delta\in D\) and put
\[
 U=F\one+\Span_F\{y_\gamma-y_\delta:\gamma\in D\}.
\]
Suppose the coordinates of \(x\in V\) are distinct algebraic integers
and
\begin{equation}\label{eq:sep}
 y_\delta\notin U,\qquad y_\sigma-y_\delta\notin U\quad(\sigma\notin D).
\end{equation}
There is a rational linear form \(\lambda\) on \(V\) such that
\[
       \lambda(\one)=0,\qquad
       \lambda_F(y_\sigma)=1\quad\Longleftrightarrow\quad \sigma\in D.
\]
If \(x\notin U+F y_\delta\), one may also require \(\lambda(x)\in\Z\).
\end{lemma}
\begin{proof}
On \(F^\Omega/U\) take the affine space of linear forms with value one
on the image of \(y_\delta\). Their common kernel is zero, as is seen by
extending this image to a basis. The unwanted equalities therefore
cut out proper affine subsets. The defining equations
\(\lambda(\one)=0,\ \lambda(y_\gamma)=1\) for \(\gamma\in D\) are
Galois stable in a rational basis of \(V\). Their reduced row echelon
form is rational by uniqueness. Thus rational solutions are dense, and
we may avoid the finitely many forbidden subsets.
If the last hypothesis holds, \(\lambda(x)\) is a free parameter.
Take a rational line through the chosen solution along which
\(\lambda(x)\) varies. Only finitely many values on this line are forbidden.
\end{proof}

\begin{proposition}\label{prop:bounds}
Use \eqref{eq:quot}, and let \(\calS\) be any finite modification of
\(\calP_E(C)\). Set \(\epsilon=2\,\one_{\{1\notin C\}}\) and put
\(r=\mu(Q)\) if \(|D|\leq2\), \(r=|Q|\) otherwise. Then
\[
 \begin{aligned}
 \mq(Q)&\leq d^*_0(\calS)\leq d^*(\calS)\leq r,\\
 \mq(Q)+\epsilon&\leq d_0(\calS)\leq d(\calS)\leq r+\epsilon .
 \end{aligned}
\]
In the first line one can take a squarefree polynomial of degree \(r\).
\end{proposition}
\begin{proof}
The lower bounds follow from Lemma~\ref{lem:necessary}. For the upper bounds
take \(F=L,\ \Gamma=Q\) in \eqref{eq:descent}. Use a minimal faithful
action for \(|D|\leq2\) and the regular action otherwise.

In choosing \(x\) we require that \(\one\) and the rows
\(y_\gamma\), \(\gamma\in D\), be independent, and that no outside
row belong to the affine span of the target rows. These conditions are open by the rank criterion for independence.
They imply \eqref{eq:sep}, as all differences of rows have coordinate
sum zero. If \(1\notin D\) and \(r>|D|+1\), we also require independence
of \(\one\) and the rows indexed by \(D\cup\{1\}\).

For the regular action take a coordinate vector. The rows are then
the coordinate basis and every required independence holds.
For a faithful action with \(|D|\leq2\) we use two observations.

\smallskip
\noindent
(i) On a real vector with distinct entries the permutations give distinct
points on a sphere. A line meets that sphere in at most two points.
Thus for one or two targets no outside row lies in their affine span.

\smallskip
\noindent
(ii) Let \(J\) be \(D\), or \(D\cup\{1\}\) when the extra independence
is required. Its members commute. Indeed, conjugation by a member of
a two-element invariant set fixes that member, hence also the other.
We have \(|J|\leq3\) and \(|J|<r\), since a proper two-element set
requires \(r\geq3\).
The corresponding permutation matrices are linearly independent. Indeed,
a dependence would be affine by row sums, and three distinct
permutation matrices cannot be collinear, again by the sphere argument.
They remain independent on the sum-zero space. A combination vanishing
there would be a multiple of the all-ones matrix, and each row has
at most \(|J|<r\) possible nonzero entries. Simultaneously diagonalize
on the complex sum-zero space and apply the matrices to a vector with
all coordinates nonzero in this eigenbasis. The resulting vectors
are independent, since a diagonal matrix killing such a vector is zero. Together with \(\one\) they give the desired
independence. This proves that a suitable minor, a polynomial over
\(\Q\), is nonzero.

\smallskip
Intersect these nonempty open sets with the distinct-coordinate locus.
Use \eqref{eq:descent} to choose \(x\in V\) in the intersection and clear denominators by
a common scaling. Lemma~\ref{lem:sep} gives \(\lambda\).
We can take \(\lambda(x)\in\Z\). This is clear if \(1\in D\) or the
extra independence holds. Otherwise \(r=|D|+1\). In the regular case
\(D\cup\{1\}=Q\). On two points we have both permutations, and on
three points two commuting distinct nonidentity permutations must be
the two three-cycles. Thus in each case
\(\sum_{\gamma\in D\cup\{1\}}y_\gamma\) is constant, giving
\(\lambda(x)=-|D|\).

Finally \(w(k)=\lambda(x^k)\) is rational, with squarefree polynomial
\(\prod_{\omega}(X-x_\omega)\in\Z[X]\). Its values in
\eqref{eq:crt} are precisely \(\lambda_F(y_\sigma)\).
Testing against \(1\) and applying Lemmas~\ref{lem:local}
and~\ref{lem:scaling} proves the first line. For the second, first replace
\(w(k)\) by
\[
                      w(k)+(1-w(1))k .
\]
This has value one at index one and the same residues at primes.
The correction is zero if \(1\in D\) and otherwise costs at most the
factor \((X-1)^2\). Now Lemma~\ref{lem:scaling} makes the comparison
integer equal to the new value at index one.
\end{proof}

\section{Individual classes of forms}\label{sec:forms}

\begin{lemma}\label{lem:dih}
For every finite abelian \(B\),
\[
           \mq(\Dih(B))=\mu(\Dih(B))=\nu(B).
\]
\end{lemma}
\begin{proof}
We use two results on permutation degrees. For an abelian group
\(B\ne1\), \(\mu(B)\) is the sum of its elementary divisors
\cite{Johnson}. If a finite group maps onto a nontrivial abelian
group, its faithful permutation degree is at least that of the quotient
\cite[Corollary~1.2]{Lee}.

If \(\exp B\mid2\), then \(\Dih(B)=B\times C_2\), so the assertion
follows at once. Otherwise let a subgroup of \(S_d\) map onto
\(\Dih(B)\). The inverse image of \(B\) already requires at least
\(\sum q_i\) points. Conversely let \(B\) act by translations on
the disjoint union of the cyclic factors. Simultaneous inversion is
not a translation on a factor of order greater than two. Adjoining it
gives the required faithful action.
\end{proof}

\begin{proof}[Proof of Theorem~\ref{thm:B}]
Let \(E\) be the ring class field of the order of discriminant
\(\Delta\) of the form. Its group over \(\Q\) is \(\Dih(A)\).
Away from \(p\mid\Delta\), representation is the Frobenius condition
\(C=\{a,a^{-1}\}\) \cite[\S\S7, 9]{Cox}. Indeed a split prime has two
prime ideals of norm \(p\), with inverse classes, and replacing a form
by its inverse preserves its represented integers.

A singleton has trivial left stabilizer. If \(a\ne a^{-1}\), a
nonidentity element stabilizing \(C\) must interchange its members,
hence equal both \(a^2\) and \(a^{-2}\). This happens precisely for
\(\ord(a)=4\), when \(N_C=\langle a^2\rangle\).
Thus \(Q=\Dih(B)\) and \(|D|\leq2\) in \eqref{eq:quot}.
Apply Proposition~\ref{prop:bounds} and Lemma~\ref{lem:dih}.
\end{proof}

\subsection{Examples}
For \(x^2+21y^2\) the reduced forms of discriminant \(-84\) are
\([1,0,21]\), \([2,2,11]\), \([3,0,7]\) and \([5,4,5]\).
All are ambiguous.
The group \(C_2^2\) gives order six, whereas \(C_4\) gives order four
for \(x^2+55y^2\).

The quotient in Theorem~\ref{thm:B} can cancel the cost of the
multiple root. At discriminant \(-356\) the reduced forms are
\[
 [1,0,89],\ [2,2,45],\ [3,\pm2,30],\ [5,\pm2,18],\
 [6,\pm2,15],\ [7,\pm6,14],\ [9,\pm2,10].
\]
The class group is cyclic of order twelve since it has just one
involution. The classes \([7,\pm6,14]\) have order four.
Indeed \(3+\sqrt{-89}\) has norm \(2\cdot7^2\) and is not divisible
by \(7\). Its ideal is the ramified prime over \(2\) times the square
of one of the primes over \(7\). The former is nonprincipal since
\(x^2+89y^2=2\) is impossible.
The principal class has minimum \(4+3=7\), the pair of order four has
minimum \(2+3+2=7\), and the other nonprincipal classes have minimum nine.

\subsection{Three optimal tests}\label{sec:three}
For \eqref{eq:forms}, in the order of their three representation sets,
Theorem~\ref{thm:B} gives
\begin{equation}\label{eq:orders}
                  d^*=(4,4,4),\qquad d=(4,6,6).
\end{equation}
All six minima can be attained with comparison integer \(1\).
In this example the lower bounds require no general theorem on
abelian quotients. The groups \(Q\) in \eqref{eq:quot} are dihedral
of order eight for the first two sets and \(C_2^2\) for the third.
None is a quotient of a subgroup of \(S_3\), by divisibility of orders.
Now apply Lemma~\ref{lem:necessary}.

For the first form use \(b\). For the second, take \(b_2\) with
polynomial \(f\) and initial vector
\((2,3,0,0)\). For the third put
\begin{equation}\label{eq:characters}
 v(2j)=0,\qquad v(2j+1)=-\frac{5^j+(-11)^j}{2}\quad(j\geq0).
\end{equation}
This sequence is integral and has polynomial \((X^2-5)(X^2+11)\).
For odd \(p\) its residue is minus half the sum of the two Legendre
symbols of \(5,-11\). For \(p\nmid110\) this is \(1\) exactly when
both symbols are \(-1\), or equivalently when Frobenius belongs to \(R\).
At \(2,5,11\) the residues are \(0,2,5\), respectively.
The splitting field here is
\(\Q(\sqrt5,\sqrt{-11})\), the field predicted by the quotient
\(C_4/\langle a^2\rangle\) for a generator \(a\).

To check \(b_2\), and at the same time obtain a common polynomial for
all three tests, let \(b_3\) have polynomial \(f\) and initial vector
\((0,-4,-3,9)\). For \(i=2,3\), use \(\lambda_i\) in place of
\(\lambda\) in \eqref{eq:quartictable}. The vectors on \(1,r,z,rz\)
are respectively \((2,10,2,14)\) and \((0,-4,-6,-22)\).
Put \(B_i(\sigma)=(\lambda_i)_H(x_\sigma)\).
The entries below are \(B_i-1\) for the two central classes and the
quadratic norms of \(B_i-1\) for the others.
\[
\begin{array}{c|rr|rrr}
 &1&c&T&S&R\\ \hline
 b_2&2&0&60/11&11&181/11\\
 b_3&-5&1&15&-20&0
\end{array}
\]
Only \(2,3,5,11,181\) need attention by Lemma~\ref{lem:local}.
Since \(181=5+11\cdot4^2\), its class is \(c\). At \(2,3,5,11\)
the two lists of residues are respectively \((0,0,1,1)\) and
\((1,0,2,3)\). Thus \(b_2\) is exact and \(b_3\) has the single extra
prime \(2\).

It follows that \(b,b_2,v\) give the first triple in \eqref{eq:orders}.
For the second use \(b(k), b_2(k)-2k, v(k)+2k\).
If a common polynomial is desired, take \(b_1=b\) and put
\(v_i(k)=2^{k-1}b_i(k)\). The zeroth terms are integral, the tests
are unchanged at odd primes, and all reject \(2\).
The \(v_i\) have the common polynomial \(16f(X/2)\).
Adding \((1-v_i(1))k\) gives a common annihilator
\(16f(X/2)(X-1)^2\).

\begin{proposition}\label{prop:two}
For \(7x^2+2xy+8y^2\) the least order of an exact test with
\(\disc(g_0)\) odd is seven, even for a test \(P(u(p))\equiv0\pmod p\)
with arbitrary \(P\in\Z[Y]\).
\end{proposition}
\begin{proof}
Both \(F\) and \(H\) are unramified at two. Apply \eqref{eq:pull}
in \(FH\) to a Frobenius at two. Its restriction to \(H\) belongs to
\(R\). If all multiplicities were at most two, Lemma~\ref{lem:local}
would force the test to accept \(2\). Thus some multiplicity is at
least three. Lemma~\ref{lem:necessary} requires at least four distinct
nonrational roots since \(Q=C_2^2\). A triple rational root costs three
further degrees and a triple nonrational root at least four.

Conversely, take
\[
                  u(k)=b_3(k)+5k+\binom{k}{2}.
\]
Here \(u(1)=1\), and the binomial coefficient corrects exactly the
prime \(2\). The annihilator \(f(X)(X-1)^3\) has squarefree part of
discriminant \(605f(1)^2=5445\).
\end{proof}

\section{Complete splitting}\label{sec:split}

\subsection{A rank criterion}
Fix \(E/\Q\) with group \(G\ne1\). In Lemma~\ref{lem:local}
take \(P(Y)=Y-u(1)\) and write \(Z=Z_{1,P}\).
The test agrees up to density zero with complete splitting in some
Galois extension if and only if \(Z\) is a subgroup of \(\Gamma\).
Indeed, such a subgroup is normal by conjugacy invariance, and the field
is then \(F^Z\). Conversely \eqref{eq:pull} with \(C=\{1\}\) gives
\(E\subseteq F\) and \(Z=\Gal(F/E)\) for any field \(E\) so recognized.

Now vary the monic squarefree polynomial \(f\in\Z[X]\) with splitting
field \(F\supseteq E\). Write \(\Gamma=\Gal(F/\Q),\ N=\Gal(F/E)\).
With \(\Omega\) the roots, \(x=(\alpha)_\alpha\) and
\(y_\sigma=(\sigma\alpha)_\alpha\), put
\[
              W_x=\Span_F\{y_n-x:n\in N\}\subseteq F^\Omega.
\]
Let \(m(E)\) be the least degree of such an \(f\) for which
\begin{equation}\label{eq:rank}
                 y_\sigma-x\notin W_x\qquad(\sigma\notin N).
\end{equation}
This is a matrix rank condition for each \(f\). It does not give a
finite list of fields to examine.

\begin{theorem}\label{thm:rank}
For every finite modification \(\calS\) of \(\Spl(E)\),
\[
      \mq(G)\leq d_0(\calS)=d(\calS)=m(E)\leq\mu(G).
\]
An optimal test can be chosen with \(u(0)=0\). Every optimal
annihilating polynomial is squarefree.
\end{theorem}
\begin{proof}
For a recurrence correct up to density zero, \(Z=N\).
The linear function of the rows in \eqref{eq:crt} kills \(W_x\) and is
nonzero on the differences in \eqref{eq:rank}. Thus the squarefree
part of its polynomial qualifies, proving
\(m(E)\leq\deg g_0\leq\deg g\).
The permutation action gives \(\mq(G)\leq m(E)\).
Conversely a faithful action of \(G\) on \(\mu(G)\) points gives a
polynomial by \eqref{eq:descent}, choosing distinct integral coordinates.
Here \(F=E,\ N=1\), so \eqref{eq:rank} holds.

Take a minimizing polynomial of degree \(d=m(E)\).
The issue in reversing the argument is to arrange
\(\lambda(\one)=0,\ \lambda(x)=1\) simultaneously.
We first show that \(N\) is intransitive on \(\Omega\).

Write \(P_\sigma v=(v_{\sigma^{-1}\alpha})_\alpha\), so
\(y_\sigma=P_{\sigma^{-1}}x\), and put \(e=|N|^{-1}\sum_{n\in N}P_n\).
The action of \(G\) on the \(N\)-orbits of ordered pairs in
\(\Omega^2\) is faithful. To see this, embed \(F\) in \(\mathbb C\).
The space \(\mathbb C W_x\) is \(N\)-stable, so its orthogonal
projection commutes with \(N\). The entries of the projection matrix
are constant on each \(N\)-orbit of ordered pairs.
If \(\sigma\) preserves every such orbit, \(P_\sigma\) commutes with
the projection. It fixes \(ex\) because the diagonal orbits
record the \(N\)-orbits on \(\Omega\).
As \(x-ex\in W_x\), this implies \(y_\sigma-x\in\mathbb C W_x\).
Ranks do not change on extending scalars, so \eqref{eq:rank} gives
\(\sigma\in N\), proving faithfulness.

If \(N\) were transitive, every orbit on pairs would meet
\(\{\alpha\}\times\Omega\) for a fixed \(\alpha\). There would be at
most \(d\) orbits, one of them the diagonal, fixed by \(G\).
Deleting it gives \(\mu(G)\leq d-1\), a contradiction.

The operator \(e\) commutes with the semilinear action in
\eqref{eq:descent} by normality of \(N\). Since \(N\) is intransitive,
\(eF^\Omega\) has dimension at least two. It is spanned by \(eV\), so
choose a nonconstant \(a\in eV\). Replace \(x\) by \(x+ta\) for
\(t\in\Q\). This leaves \(W_x\) unchanged. Distinct coordinates and
\eqref{eq:rank} persist outside a finite set of \(t\), since they
hold at zero. We may in addition arrange \(ex\notin F\one\).
Clear denominators by common scaling. The action on the new roots
remains faithful.

Now \(x\notin W_x+F\one\), since \(eW_x=0\). Also no difference in
\eqref{eq:rank} belongs to \(W_x+F\one\), by coordinate sums.
Lemma~\ref{lem:sep}, with \(D=N,\ \delta=1\), gives the required
functional. Apply Lemma~\ref{lem:scaling} to \(w(k)=\lambda(x^k)\)
to obtain \(d(\calS)\leq m(E)\). The initial inequalities prove the
assertion about squarefreeness as well.
\end{proof}

In particular the two group bounds agree for abelian groups
\cite{Lee}, for generalized dihedral groups by Lemma~\ref{lem:dih},
and for groups with no nontrivial abelian normal subgroup
\cite[Theorem~1]{KP}. The restriction \(G\ne1\) is necessary.
An order-one integral recurrence accepts every prime by Fermat's
theorem. To delete a nonempty finite set of primes with product \(M\),
one can use \(u(0)=0,\ u(1)=1\) and \(X(X-M)\).

\subsection{Separating all conjugacy classes}

\begin{proposition}\label{prop:faithful}
Given a faithful \(G\)-set \(\Omega\) of size \(d\), there is an exact
test for \(\Spl(E)\) of order \(d\) with \(u(0)=0,\ u(1)=1\).
Its roots form the given \(G\)-set, and its splitting field is \(E\).
Outside a finite set the residue \(u(p)\bmod p\) distinguishes all
Frobenius classes by polynomial congruences.
\end{proposition}
\begin{proof}
Take \(F=E\) in \eqref{eq:descent} and put
\(\mathcal O=\prod_i\OO_{E^{H_i}}\). Choose \(x\in\mathcal O\)
with distinct coordinates. We may assume \(\one,x\) extend to an
integral basis of \(\mathcal O\). Indeed \(\mathcal O/\Z\one\) is
torsion free. Divide the class of \(x\) by its content there and lift.
The resulting affine change preserves distinctness.

Choose \(\lambda\colon\mathcal O\to\Z\) with
\(\lambda(\one)=0,\ \lambda(x)=1\). We can arrange that all
\(B(\sigma)=\lambda_E(y_\sigma)\) are distinct. For \(\sigma\ne\tau\)
the vector \(y_\sigma-y_\tau\) is nonzero and has coordinate sum
zero, so is not constant. Thus its evaluation is not identically
zero on this affine space of forms. The remaining integral basis
values are Zariski dense, so we can avoid all the equalities.

For \(w(k)=\lambda(x^k)\), every split prime is accepted, including
primes dividing the index of \(\Z[x]\) in \(\mathcal O\). Indeed
\(\mathcal O/p\mathcal O\simeq\F_p^d\) at such a prime. There are
only finitely many extra primes by Lemma~\ref{lem:local}. Removing them
as in Lemma~\ref{lem:scaling} requires \(A=1\) and preserves each
\(B(\sigma)\), since scaling the roots by \(M\) scales the functional
by \(M^{-1}\).

For each class \(C\) take \(R_C(Y)=\prod_{\sigma\in C}(Y-B(\sigma))\).
By equivariance and injectivity, these are the distinct minimal
polynomials of the class values over \(\Q\). Exclude primes dividing
the discriminant of the scaled polynomial, denominators of the \(R_C\)
or numerators of their pairwise resultants. At every remaining prime
exactly one \(R_C(u(p))\) vanishes modulo \(p\), by Lemma~\ref{lem:local}.
\end{proof}

\subsection{Rigidity at a prime power}

\begin{lemma}\label{lem:rigid}
Suppose \(\Gamma\leq S_q\) maps onto a group containing an element of
prime-power order \(q=\ell^a>1\). The map is an isomorphism and the
action is transitive.
\end{lemma}
\begin{proof}
A lift \(z\) has order divisible by \(q\). As \(q\) is a prime power,
one of its cycle lengths is divisible by \(q\). Hence it is a full cycle and
\(\langle z\rangle\) misses the kernel \(N\) except at \(1\).
If \(N\ne1\), normality and transitivity make its orbits of equal size greater than one, so
\(\ell\mid |N|\). For a Sylow \(\ell\)-subgroup \(P\) containing \(z\),
\(P\cap N\) is nontrivial and normal in \(P\), hence meets \(Z(P)\)
nontrivially. But \(Z(P)\subseteq C_{S_q}(z)=\langle z\rangle\).
\end{proof}

For \(x^2+55y^2\), every optimal polynomial is therefore an
irreducible quartic with splitting field \(H\).
For \(5x^2+11y^2\), every optimal polynomial for \eqref{eq:test}
has the form \((X-c)^2g(X)\), with \(c\in\Z\) and \(g\) an irreducible
quartic with splitting field \(H\).
Indeed Lemma~\ref{lem:necessary} leaves exactly four distinct
nonrational roots, on which Lemma~\ref{lem:rigid} applies.
Repeating any of them would repeat all four.

\subsection{The error below the minimum}
If \(F\) is the splitting field of a recurrence, put
\(I=E\cap F,\ J=\Gal(F/I),\ k=[E:I]\), and use \(Z\) as above.
Each \(\sigma\in\Gamma\) has \(k\) lifts to \(\Gal(EF/\Q)\).
Precisely one fixes \(E\) if \(\sigma\in J\), and none otherwise.
Thus the density of the symmetric difference with \(\Spl(E)\) is
\[
 \frac1{|G|}+\frac{|Z|}{|\Gamma|}
          -\frac{2|Z\cap J|}{k|\Gamma|}.
\]
Below \(\mq(G)\) we have \(k\geq2\). The error is at least \(1/|G|\),
attained by \(u(k)=k\) when order two is allowed.

For \(E=H\) and order at most three, \(k\geq4\) since
\([I:\Q]\mid\gcd(8,6)\). A squarefree polynomial forces \(1\in Z\),
giving at least \(1/8+1/12=5/24\).
Equality holds precisely for an \(S_3\)-cubic whose quadratic subfield
lies in \(H\) and for which \(Z=\{1\}\).
For instance \(X^3+X^2+X-1\) is irreducible of discriminant \(-44\).
Its quadratic subfield is \(\Q(\sqrt{-11})\). Take \((0,1,-1)\), the standard
shift at \(z=0\) in Proposition~\ref{prop:cubic}. Since the discriminant
is not a square, only the identity gives the required value.

\section{Two fields with the same group}\label{sec:fields}

Let \(U=\mathrm{UT}_3(\F_3)\) be the group of upper unitriangular
matrices, \(z\) a generator of its center, and
\[
       D=\langle(z,z^{-1})\rangle,\qquad G=(U\times U)/D .
\]
The group \(G\) has order \(3^5\), exponent three, and center of order
three equal to the commutator subgroup. Indeed the commutator on
\(U/Z(U)\) is the determinant of the two first-superdiagonal
coordinates. On \(V=G/Z(G)\simeq\F_3^4\) it gives the sum of two
determinants, a nondegenerate alternating form denoted by
\(\langle\ ,\ \rangle\).

The passage from a direct product to a central product is a familiar
way to increase the permutation degree (compare the example of
P.~M. Neumann in \cite[pp.~311--312]{KP}). To distinguish the fields
we need a restriction on \emph{all} permutation groups of degree
less than \(27\) mapping onto \(G\). It concerns the pairs of
commuting elements of \(G\) which admit commuting lifts.

\begin{lemma}\label{lem:cover}
Let a \(3\)-group \(P\leq S_d\), \(d<27\), map onto \(G\). Then
\(d\geq18\). There is an orthogonal decomposition
\(V=V_1\perp V_2\) into nondegenerate planes such that the images of
any two commuting elements of \(P\) have dependent projections to
each \(V_i\).
\end{lemma}
\begin{proof}
The orbit lengths are \(1,3,9\). Project \(P\) onto the union of its
nine-point orbits and call the image \(R\). The discarded projections
are abelian. Thus the kernel is central and any commuting pair in
\(R\) has commuting lifts. In particular the map to \(V\) factors
through a surjection \(\psi\colon R\to V\) sending commuting pairs to
orthogonal pairs.

On nine points a Sylow \(3\)-subgroup is
\[
 W=M\rtimes\langle t\rangle,\qquad M=\F_3^3,
\]
where \(t\) cycles the three coordinates. Indeed \(|W|=3^4\), the full \(3\)-part of \(9!\).
A transitive subgroup projects onto \(\langle t\rangle\), and its
intersection with \(M\) is cyclic as an \(\F_3[t]\)-module, since
\(M\simeq\F_3[T]/(T-1)^3\). Hence it needs at most two generators.
At least one orbit image is nonabelian since \(G\) is.
If there were only one, projection onto it
would have central kernel and \(V\) would have dimension at most two.
There must therefore be two nine-point orbits, both with nonabelian
images. In particular \(d\geq18\) and \(R\leq W_1\times W_2\).

Put \(J=R\cap(M_1\oplus M_2)\) and let \(T=R/J\leq C_3^2\).
If \(T\) were cyclic, a generator would act nontrivially on both blocks.
Its fixed space on \(M_1\oplus M_2\) has dimension two. By rank-nullity,
\(\dim(J/[R,J])=\dim J^T\leq2\), giving \(\dim V\leq3\).
Hence \(T=C_3^2\).

Let \(J_i\) be the projections of \(J\) and set \(L_i=t_i-1\).
Lifting the two generators of \(T\) separately gives
\[
              B:=[R,J]=L_1J_1\oplus L_2J_2 .
\]
Since \(\psi\) kills \(B\) and both \(J_i\) are cyclic modules,
\[
 4=\dim V\leq2+\dim(J/B)
         \leq2+\sum_i\dim(J_i/L_iJ_i)\leq4 .
\]
Thus \(J=J_1\oplus J_2\), both \(J_i\) are nonzero and
\(\ker(\psi|_J)=B\). Write the two lifts as
\(((a,t_1),(b,1))\) and \(((c,1),(d',t_2))\).
Their commutator \((L_1c,-L_2b)\) belongs to \(J\cap\ker\psi=B\).
Every nonzero submodule of \(M_i\) contains \(\ker L_i\), so
\(c\in J_1,\ b\in J_2\). Removing these entries shows that
\(R=U_1\times U_2\) is the direct product of its projections.

The spaces \(V_i=\psi(U_i)\) are orthogonal, each of dimension at
most two, and they span \(V\). Hence they are nondegenerate planes.
Each map \(U_i/\Phi(U_i)\to V_i\) is an isomorphism by the generator
bound, where \(\Phi\) denotes the Frattini subgroup. Two elements with
independent images would generate \(U_i\) by the Burnside basis theorem,
and so could not commute.
\end{proof}

\subsection{The two degrees}
A Sylow \(3\)-subgroup of any group mapping onto \(G\) still maps
onto \(G\). Hence \(\mq(G)\geq18\). Equality is attained by \(U\times U\)
acting separately on two nine-point sets. In each factor take the
cosets of a noncentral subgroup of order three. Its core is trivial,
since every nontrivial normal subgroup of a finite \(3\)-group meets
the center nontrivially.

In a faithful action of \(G\), some stabilizer misses the center
except at \(1\). It projects injectively to a totally isotropic subspace
of \(V\), so has order at most nine. Conversely a maximal totally
isotropic plane \(L\) has elementary abelian inverse image of order
\(27\). A complement to \(Z(G)\) in this inverse image has order
nine and trivial core. Thus \(\mu(G)=27\).

We use Neukirch's theorem on solvable embedding problems
\cite{Neukirch}, in the form of \cite[Theorem~0.2.7]{Neftin}.
For a finite solvable group of odd order over \(\Q\) one may prescribe,
up to conjugacy, homomorphisms from finitely many local absolute
Galois groups and obtain a global epimorphism. Indeed the base extension
is trivial, the exponent of the kernel is prime to the
number of roots of unity in \(\Q\), and the other local problems
have trivial solutions. It is important here that one may prescribe the images as subgroups
up to conjugacy.

\subsection{Minimum eighteen}
Realize \(U\times U\) over \(\Q\) with field \(F_1\) and put \(E_1=F_1^D\).
For the action of \(U\times U\) on \(\Omega_1\sqcup\Omega_2\) above, we show that for
a generic vector \(x\) the four vectors
\[
                   (y_n)_{n\in D},\qquad y_s
\]
are independent for each \(s\notin D\).
Choose \(i\in\Omega_1,\ j\in\Omega_2\) for which
\(s^{-1}(i,j)\notin D(i,j)\). Otherwise, since \(z\) acts freely on
each orbit, fixing \(i\) would determine the power of \(z\) for
every \(j\) and conversely. Faithfulness would give \(s\in D\).
At \(x=e_i+e_j\), the three \(D\)-translates have disjoint two-point
supports. The fourth translate is supported on a different pair,
hence lies outside their span.

Intersect these nonempty open conditions with the distinct-coordinate
locus. By \eqref{eq:descent} we can take equivariant integral coordinates
there. Independence implies \eqref{eq:rank}, so
\(d(\Spl(E_1))=18\) by Theorem~\ref{thm:rank}.

\subsection{Minimum twenty-seven}
For every maximal totally isotropic plane \(L\subset V\), choose a
different prime \(\ell_L\equiv1\pmod9\) by Dirichlet's theorem.
At this prime prescribe a map into \(G\) with image a complement
as above. Such a group \(C_3^2\) is realized over \(\Q_{\ell_L}\)
by the compositum of its unramified cubic extension and the totally
ramified cyclic extension obtained by adjoining \(\sqrt[3]{\ell_L}\).
The latter is cyclic since \(\Q_{\ell_L}\) contains the cube roots of
unity. Neukirch's theorem gives a \(G\)-extension \(E_2/\Q\).
Conjugation does not change the prescribed images in \(V\).

Suppose \(F/\Q\) is Galois, contains \(E_2\), and has group
\(\Gamma\leq S_d\) with \(d<27\).
Fix \(P\in\operatorname{Syl}_3(\Gamma)\). At \(\ell=\ell_L\) a
Sylow \(3\)-subgroup \(P_L\) of a decomposition group maps onto
the prescribed local group. We claim that \(P_L\) is abelian.
It embeds in the quotient by wild inertia since \(\ell\ne3\).
Its inertia subgroup there is cyclic of order dividing nine, since
every \(3\)-element of \(S_d\) has order dividing nine.
Conjugation on tame inertia acts by powers of \(\ell\), hence trivially
on this subgroup as \(\ell\equiv1\pmod9\).
The quotient by inertia is cyclic. This proves the claim.

Conjugate all the \(P_L\) into \(P\). Their images in \(V\) are
still the planes \(L\). Lemma~\ref{lem:cover} would give a decomposition
\(V_1\perp V_2\) such that every \(L\) projects to a space of dimension
at most one on each side. Choose bases \(e_i,f_i\) of \(V_i\) with
\(\langle e_i,f_i\rangle=1\). Then
\[
                    \langle e_1+e_2,\ f_1-f_2\rangle_{\F_3}
\]
is totally isotropic and projects onto both planes.
This contradiction gives \(d(\Spl(E_2))=27\) by
Theorem~\ref{thm:rank}, completing the proof of Theorem~\ref{thm:C}.

\appendix
\section{A prescribed initial vector}\label{sec:appendix}

Let \(g\in\Z[X]\) be monic and squarefree of degree \(d\geq2\).
Write \(\ell(P)=[X^{d-1}](P\bmod g)\), where the remainder has degree
less than \(d\). Thus \(a_k=\ell(X^k)\) has initial vector
\((0,\ldots,0,1)\). Consider the test \(a_{p+d-2}\equiv1\pmod p\).
A related criterion of Saito \cite[Theorem~1]{Saito} assumes a
nonvanishing condition. We call a translation \emph{exceptional} if
the resulting test accepts infinitely many primes that do not split
completely in the splitting field of \(g\).

For \(z\in\Z\), put
\[
                 v_z(k)=\ell\bigl((X+z)^{d-2}X^k\bigr).
\]
It has polynomial \(g\) and \(v_z(0)=0,\ v_z(1)=1\). If \(a_k^{(z)}\) is the corresponding
standard sequence for \(g(X-z)\), then
\begin{equation}\label{eq:translate}
                 a^{(z)}_{p+d-2}\equiv v_z(p)\pmod p
\end{equation}
at every prime. Indeed translation preserves the coefficient of
degree \(d-1\) in a remainder, and \((X+z)^p\equiv X^p+z\pmod p\).
The extra term \(z(X+z)^{d-2}\) has degree less than \(d-1\).

\begin{theorem}\label{thm:translation}
Let \(\Gamma\) be the Galois group of \(g\), with \(c(\Gamma)\)
conjugacy classes. At most
\[
                     (d-2)(c(\Gamma)-1)
\]
integers \(z\) give infinitely many false positives for complete
splitting in \eqref{eq:translate}.
If \(r(\Gamma)\) counts the simultaneous conjugation orbits on
unordered pairs of distinct elements, then outside at most
\((d-2)r(\Gamma)\) integers the values \(B_z(\sigma)\) of
\eqref{eq:crt} for \(v_z\) are pairwise distinct.
\end{theorem}
\begin{proof}
Take the representatives of \(H_\sigma,H_\tau\) of degree less than \(d\)
and put \(P=H_\sigma-H_\tau\), where \(\sigma\ne\tau\).
The values of \(P\) at the roots have sum zero and are not all zero.
Thus \(m=\deg P\) satisfies \(1\leq m\leq d-1\). In
\[
 B_z(\sigma)-B_z(\tau)=\ell\bigl((X+z)^{d-2}P(X)\bigr)
\]
the first power \(X^i\) in the expansion of \((X+z)^{d-2}\) to
contribute is \(i=d-1-m\). Consequently this polynomial in \(z\)
has degree \emph{exactly} \(m-1\), with leading coefficient
\(\binom{d-2}{m-1}[X^m]P\).

For rational \(z\), equality for one pair implies equality for every
simultaneous conjugate pair. This gives the second bound. For the
first, take \(\tau=1\) and use \(B_z(1)=1\) and
Lemma~\ref{lem:local}.
\end{proof}

\begin{proposition}\label{prop:cubic}
For an irreducible cubic \(g=X^3-s_1X^2+s_2X-s_3\) of discriminant
\(\Delta\), the exceptional integers are exactly the solutions of
\begin{equation}\label{eq:cubic}
        \bigl(s_1s_2-9s_3+2z(s_1^2-3s_2)\bigr)^2=9\Delta .
\end{equation}
They occur only for cyclic cubics, with error density \(1/3\).
For \(X^3-5X^2+6X-1\) they are \(0,-3\), so the first bound of
Theorem~\ref{thm:translation} is sharp.
\end{proposition}
\begin{proof}
Write the roots as \(a,b,c\) and put \(h_a=(a+z)/g'(a)\), cyclically.
By \eqref{eq:binet}, \(B_z(\sigma)=\sum h_a\sigma(a)\), with
\(\sum h_a=0,\ \sum ah_a=1\).
A transposition \((a\,b)\) gives difference
\((h_a-h_b)(b-a)\) from \(1\). If it vanished, conjugacy would
force all three coefficients equal, contradicting the two sums.

For \(\sigma=(a\,b\,c)\) and \(V=(a-b)(b-c)(c-a)\) one has
\[
\begin{aligned}
 B_z(\sigma)+B_z(\sigma^2)&=-1,\\
 V\bigl(B_z(\sigma)-B_z(\sigma^2)\bigr)
 &=-\sum_{\rm cyc}(a+z)(b-c)^2\\
 &=-s_1s_2+9s_3-2z(s_1^2-3s_2).
\end{aligned}
\]
One of the values is \(1\) precisely when their squared difference
is nine. Since \(V^2=\Delta\), this is \eqref{eq:cubic}. It forces
\(\Delta\) to be a square, and exactly one of the two nonidentity
elements gives \(1\). In the example the equation is
\((21+14z)^2=441\).
\end{proof}

\subsection*{The quartic again}
Return to \eqref{eq:basis}. For any initial vector of \eqref{eq:b} put
\(U=\lambda(r)\), \(V=\lambda(z)\), \(W=\lambda(rz)\).
Apply \(\lambda_H\) to
\(4(x_\sigma-x)=r_\sigma-r+2(z_\sigma-z)\) in
\eqref{eq:quartictable}. The conditions for \(B(\sigma)=u(1)\) are
\[
\begin{array}{c|l}
 c & V=0\\
 T & V=W=0\\
 S & U+V=3V+W=0\\
 R & U+V=3W-11V=0 .
\end{array}
\]
Their contributions to the error density are \(1/8,2/8,2/8,2/8\),
respectively. The last two rows can occur together only when
\(U=V=W=0\). Thus the possible densities are
\(0\), \(1/8\), \(1/4\), \(3/8\) and \(7/8\).
All occur, since \(1,r,z,rz\) form a basis and one may clear denominators.

Write \(t\) for the translation parameter. The initial vector of \(v_t\)
is \((0,1,2t-1,t^2-2t)\), giving
\[
          V=1-t^2,\qquad U+V=t^2+3,\qquad W=t^2+8t-1.
\]
Thus only \(t=\pm1\) give infinitely many errors, both of density
\(1/8\). No translation is exact, since \(v_t(2)=2t-1\) is odd and
\(f\bmod2\) is irreducible. At \(t=0\) the value of \(B_0(c)-1\)
and the norms of \(B_0-1\) on \(T,S,R\) are
\(-1,3/11,11/5,136/55\). This leaves \(2,3,5,11,17\), with residues
\(1,0,1,6,1\). The errors are exactly \(2,5,17\).

\section*{Acknowledgments}
The author thanks Jon Grantham for communicating the application of
his construction of Carmichael numbers to Ratajczak's recurrence
in \S\ref{sec:composite}, and Koji Tasaka for helpful discussions.

\section*{Use of AI tools}
The author used Gemini~4~Neon and ChatGPT for mathematical exploration,
drafting, revision, and symbolic and numerical checks.


\begin{thebibliography}{99}

\bibitem{BGY}
W.~D. Banks, A.~M. G\"ulo\u{g}lu and A.~M. Yeager,
\emph{Carmichael meets Chebotarev},
Canad. Math. Bull. \textbf{56} (2013), no.~4, 695--708.

\bibitem{BK}
D.~Bernardi and A.~Kraus,
\emph{Id\'eaux premiers totalement d\'ecompos\'es et sommes de Newton},
J. Th\'eor. Nombres Bordeaux \textbf{34} (2022), no.~2, 517--536.

\bibitem{Cox}
D.~A. Cox,
\emph{Primes of the Form $x^2 + ny^2$: Fermat, Class Field Theory, and Complex Multiplication},
3rd ed., AMS Chelsea Publishing, vol.~387, American Mathematical Society, Providence, RI, 2022.

\bibitem{DD}
T.~Dokchitser and V.~Dokchitser,
\emph{Identifying Frobenius elements in Galois groups},
Algebra Number Theory \textbf{7} (2013), no.~6, 1325--1352.

\bibitem{Grantham}
J.~Grantham,
\emph{There are infinitely many Perrin pseudoprimes},
J.\ Number Theory \textbf{130} (2010), no.~5, 1117--1128.

\bibitem{HK}
H.~Hori and M.~Kida,
\emph{Linear recurrent sequences providing decomposition law in number fields},
Ramanujan J.\ \textbf{66} (2025), Paper No.~58.

\bibitem{Johnson}
D.~L. Johnson, \emph{Minimal permutation representations of finite groups},
Amer. J. Math. \textbf{93} (1971), 857--866.
\bibitem{KP}
L.~G. Kov\'acs and C.~E. Praeger,
\emph{On minimal faithful permutation representations of finite groups},
Bull.\ Austral.\ Math.\ Soc.\ \textbf{62} (2000), 311--317.

\bibitem{Lee}
K.-H.~Lee, F.~Levkovich-Maslyuk, V.~Mirjani\'c, C.~Mishra, T.~Oliver,
K.~Rekv\'enyi and N.~Saunders, \emph{Proof of the abelian quotients conjecture for finite groups},
\href{https://arxiv.org/abs/2612.17646v1}{arXiv:2612.17646v1}, 2026.
\bibitem{Neftin}
D.~Neftin, \emph{Admissibility of Finite Groups over Number Fields}, Ph.D. thesis,
Technion, 2011.
\bibitem{Neukirch}
J.~Neukirch, \emph{On solvable number fields}, Invent. Math. \textbf{53} (1979), 135--164.
\bibitem{ANT}
J.~Neukirch,
\emph{Algebraic Number Theory},
Grundlehren der mathematischen Wissenschaften, vol.~322, Springer-Verlag, Berlin, 1999.

\bibitem{OEIS}
OEIS Foundation Inc.,
\emph{The On-Line Encyclopedia of Integer Sequences},
\href{https://oeis.org/A033235}{A033235} (\emph{Primes of the form $x^2 + 55y^2$}), conjecture by L.~Ratajczak (April 9, 2017).

\bibitem{Rosen}
J.~Rosen,
\emph{A finite analogue of the ring of algebraic numbers},
J.\ Number Theory \textbf{208} (2020), 59--71.

\bibitem{RTTY}
J.~Rosen, Y.~Takeyama, K.~Tasaka and S.~Yamamoto,
\emph{The ring of finite algebraic numbers and its application to the law of decomposition of primes},
J.\ Number Theory \textbf{263} (2024), 335--365.

\bibitem{Saito}
S.~Saito,
\emph{The $k$th-order Fibonacci--Lucas sequences and their applications to some generalized higher reciprocity law},
SUT J.\ Math. \textbf{42} (2006), no.\ 2, 207--224.

\bibitem{WL}
K.~S. Williams and D.~Liu,
\emph{Representation of primes by the principal form of negative discriminant $\Delta$ when $h(\Delta)$ is $4$},
Tamkang J.\ Math.\ \textbf{25} (1994), no.~4, 321--334.

\end{thebibliography}
\end{document}